\documentclass[11pt]{article}
\usepackage[a4paper,margin=1in]{geometry}
\usepackage{amsmath,amssymb,amsthm,mathtools,bm}
\usepackage{microtype}
\usepackage[hidelinks]{hyperref}

\newtheorem{theorem}{Theorem}[section]
\newtheorem{proposition}[theorem]{Proposition}
\newtheorem{lemma}[theorem]{Lemma}
\newtheorem{corollary}[theorem]{Corollary}

\newcommand{\Sn}{\mathbb S^n}
\newcommand{\Om}{\Omega}
\newcommand{\Sig}{\Sigma}
\newcommand{\dd}{\,\mathrm d}
\newcommand{\grad}{\nabla}
\newcommand{\Lap}{\Delta}
\newcommand{\R}{\mathbb R}
\newcommand{\divg}{\operatorname{div}}
\newcommand{\ip}[2]{\left\langle #1,#2\right\rangle}
\newcommand{\Qf}{\mathcal Q}
\newcommand{\Edef}{\mathcal E}

\title{Stable Extremal Domains on Spheres\\[0.3em]
\large A Complete Classification for the First Dirichlet Eigenvalue}
\author{Shuhei Kitano}
\date{}

\begin{document}
\maketitle

\begin{abstract}
Geodesic balls minimize the first Dirichlet eigenvalue among domains of prescribed volume on round spheres, but non-ball extremal domains exist.  We prove that every connected smooth stable extremal domain in $\mathbb S^n$ is a geodesic ball for $n\ge3$, without any additional geometric or spectral assumption.
Together with the two-dimensional theorem of Cavalcante and Nunes, this completes the classification of stable extremal domains on round spheres in every dimension $n\ge2$.
\end{abstract}

\begingroup
\renewcommand{\thefootnote}{}
\footnotetext{\textbf{Keywords.} First Dirichlet eigenvalue; stable extremal domains; Laplace--Beltrami operator; shape optimization; overdetermined problems; spherical rigidity.\par
\textbf{Mathematics Subject Classification (2020).} Primary 58J50; Secondary 49Q10, 49R05, 35P15.}
\endgroup

\section{Introduction}
The first Dirichlet eigenvalue provides a classical model of shape rigidity under a volume constraint.  The Faber--Krahn inequality \cite{Faber,Krahn} states that if $\Omega\subset\mathbb R^n$ is a bounded domain and $B\subset\mathbb R^n$ is a ball with $|\Omega|=|B|$, then
\[
\lambda_1(\Omega)\ge \lambda_1(B),
\]
with equality if and only if $\Omega$ is a ball, up to translation.  Thus balls are the unique global minimizers of the first Dirichlet eigenvalue among domains of prescribed volume.  The analogous statement holds on the round sphere: among domains of prescribed volume, geodesic balls, up to ambient isometries, uniquely minimize the first Dirichlet eigenvalue \cite{Sperner}.

At the local variational level, a smooth domain is called \emph{extremal} if the first Dirichlet eigenvalue is stationary under smooth volume-preserving deformations, and \emph{stable} if its second variation is nonnegative for every such deformation.  Thus, from the variational point of view,
\[
 \{\text{global minimizers}\}
 \subset
 \{\text{stable extremal domains}\}
 \subset
 \{\text{extremal domains}\}.
\]
See, for example, \cite{ElSoufiIlias,PacardSicbaldi} for the variational framework.

In Euclidean space, even the weakest class in this hierarchy is rigid.  By the Hadamard variational formula, extremality is equivalent to the overdetermined boundary condition that the positive first Dirichlet eigenfunction have constant normal derivative on the boundary.  Serrin's symmetry theorem \cite{Serrin} then implies that the domain is a ball.  The corresponding rigidity holds in hyperbolic space and for domains contained in a hemisphere of the round sphere by Kumaresan and Prajapat \cite{KumaresanPrajapat}.  In dimension two, Espinar and Mazet \cite{EspinarMazet} proved that a topological disk in $\mathbb S^2$ supporting the corresponding positive overdetermined eigenfunction problem must be a geodesic disk.

On the full round sphere the situation is fundamentally different.  Geodesic balls remain the global minimizers, but first-order criticality no longer implies rigidity: there exist extremal domains in $\mathbb S^n$ which are not geodesic balls.  Classical homogeneous-boundary constructions already yield non-ball overdetermined first-eigenvalue domains on spheres, hence extremal domains; see Shklover \cite{Shklover} and the discussion in \cite{CavalcanteNunes}.  More recently, Hines, Kolesar, and McGrath \cite{HinesKolesarMcGrath} constructed nonrotational extremal domains in $\mathbb S^2$ and $\mathbb S^3$, with $\lambda_1=2$ and $3$, respectively; in $\mathbb S^2$ their examples can have arbitrarily many boundary components.  Thus the failure of first-order rigidity is not confined to examples with continuous symmetry, and on the sphere there is a genuine gap between global minimality and mere criticality.

A natural intermediate question is whether rigidity is recovered by imposing stability.  Building on earlier Euclidean second-variation work, notably Shimakura \cite{Shimakura}, Cavalcante and Nunes \cite{CavalcanteNunes} developed a second-variation formulation and stability criterion for extremal domains in Riemannian manifolds.  They proved that every stable extremal domain in $\mathbb S^2$ is a geodesic disk and, in higher-dimensional spheres, obtained rigidity under the additional assumption that the boundary is minimal.\footnote{Higher-dimensional rigidity under the additional assumption $\lambda_1(\Omega)=n$ was also announced by Nunes in a 2026 conference abstract describing joint work with Cavalcante; see~\cite{NunesEGD2026}.}  Theorem~\ref{thm:main} answers, for $n\ge3$, the higher-dimensional classification question raised in \cite{CavalcanteNunes} without any additional geometric or spectral assumption.

\begin{theorem}\label{thm:main}
Let $n\ge3$, and let $\Omega\subset\mathbb S^n$ be a connected domain with smooth nonempty boundary.  If $\Omega$ is a stable extremal domain for the first Dirichlet eigenvalue, then $\Omega$ is a geodesic ball.
\end{theorem}

Together with the two-dimensional result of Cavalcante and Nunes, Theorem~\ref{thm:main} classifies connected stable extremal domains on $\mathbb S^n$ for every $n\ge2$.

This variational problem has a close analogue in the theory of constant mean curvature hypersurfaces.  Minimal hypersurfaces are critical points of area under unrestricted variations, whereas criticality under a fixed enclosed volume gives constant mean curvature.  Replacing boundary area by the first Dirichlet eigenvalue leads to extremal domains, with constant normal derivative of the eigenfunction playing the role of constant mean curvature.  Barbosa, do Carmo, and Eschenburg \cite[Theorem 1.2]{BarbosaDoCarmoEschenburg} proved that the closed, connected, orientable hypersurfaces of the round sphere that have constant mean curvature and are stable under volume-preserving variations are precisely the geodesic spheres.  This analogy is emphasized in \cite{CavalcanteNunes}; Theorem~\ref{thm:main} gives the corresponding spectral rigidity in higher dimensions.

The examples of Hines, Kolesar, and McGrath also connect this problem to the one-phase Bernoulli free-boundary problem.  If an extremal domain $\Omega\subset\mathbb S^n$ satisfies $\lambda_1(\Omega)=n$, and $\phi$ is its positive first eigenfunction with constant outward normal derivative $c<0$, then
\[
 U(r\theta):=\frac{r\phi(\theta)}{|c|},\qquad r>0,\quad\theta\in\Omega,
\]
is harmonic in the cone over $\Omega$ and satisfies $U=0$ and $|\nabla U|=1$ on its lateral boundary away from the vertex; see \cite{HinesKolesarMcGrath}.  This correspondence concerns solutions: volume-constrained stability of the spherical eigenvalue problem and stability of the Bernoulli cone involve different classes of variations.  Low-dimensional rigidity is known for stable Bernoulli cones \cite{CaffarelliJerisonKenig,JerisonSavin} and, more recently, for global classical stable solutions \cite{ChanFernandezRealFigalliSerra,FernandezRealSerra}.  De Silva and Jerison \cite{DeSilvaJerison} constructed a singular energy-minimizing cone in $\mathbb R^7$.

The broad strategy of using stability to force rotational symmetry and then excluding rotational annuli already appears in the two-dimensional work of Cavalcante and Nunes \cite{CavalcanteNunes}.  The main new ingredient here is a family of normalized conformal derivatives along the latitudes of a suitably chosen axis.  We choose the axis at a critical point of the integral of spherical distance; the resulting balance condition makes all these derivatives admissible for the stability form.  Their summed stability form is a negative multiple of the angular energy when $n\ge4$ and vanishes when $n=3$.  In the latter case, equality in stability gives interior equations that force the angular energy to vanish as well.  The test functions are Lipschitz at the two poles, and an $H^1$ approximation justifies their use even when a pole belongs to the closure of the domain.  A rotational domain is then either a geodesic ball or a spherical band.  Extremality forces any such band to be symmetric about the equator, which is incompatible with the nonzero barycenter of a stable extremal domain.

\section{Preliminaries and the stability criterion}
Let $\Om\subset\Sn$ be a connected domain with smooth nonempty boundary $\Sig=\partial\Om$.  We use the notation and stability framework of Cavalcante and Nunes \cite{CavalcanteNunes}.  Write $g$ and $\nabla$ for the round metric and its Levi-Civita connection, and $\dd V$ and $\dd A$ for the induced volume and boundary measures.

We first make the deformation terminology precise.  Let $V$ be a smooth vector field on $\Sn$ with local flow $\{\Phi_s\}$.  The corresponding deformation and its normal velocity are
\[
    \Om_s:=\Phi_s(\Om),
    \qquad \eta:=\ip{V}{\nu}\quad\text{on }\Sig,
\]
where $\nu$ is the outward unit normal.  We call the deformation volume-preserving if $|\Om_s|=|\Om|$ for all sufficiently small $s$.  The first variation of volume is
\[
    \left.\frac{d}{ds}\right|_{s=0}|\Om_s|
    =\int_\Sig\eta\,\dd A,
\]
so every volume-preserving deformation satisfies
\[
    \int_\Sig\eta\,\dd A=0.
\]
The domain $\Om$ is \emph{extremal} if
\[
    \left.\frac{d}{ds}\right|_{s=0}\lambda_1(\Om_s)=0
\]
for every smooth volume-preserving deformation, and it is \emph{stable} if, in addition,
\[
    \left.\frac{d^2}{ds^2}\right|_{s=0}\lambda_1(\Om_s)\ge0
\]
for every such deformation.

Let
\begin{equation}\label{eq:eigen}
\begin{cases}
-\Lap\phi=\lambda\phi & \text{in }\Om,\\
\phi=0 & \text{on }\Sig,\\
\phi>0 & \text{in }\Om,
\end{cases}
\qquad \lambda=\lambda_1(\Om),
\end{equation}
with normalization
\[
\int_\Om\phi^2\,\dd V=1.
\]
Writing $\phi_\nu:=\partial_\nu\phi$, the Hadamard variational formula gives
\[
    \left.\frac{d}{ds}\right|_{s=0}\lambda_1(\Om_s)
    =-\int_\Sig (\phi_\nu)^2\eta\,\dd A.
\]
Together with the zero-mean condition on $\eta$, this shows that extremality is equivalent to $(\phi_\nu)^2$ being constant on $\Sig$.  Since $\phi>0$ in $\Om$, the Hopf lemma gives
\[
\phi_\nu=c\qquad\text{on }\Sig,
\]
where $c<0$ is constant.  We use the sign convention
\[
 H:=\operatorname{div}_{\Sig}\nu
\]
for the mean curvature of $\Sig$ with respect to the outward unit normal.

The following result converts stability into a condition on bulk test functions $v$, distinct from the deformation velocity $\eta$.

\begin{proposition}[Cavalcante--Nunes stability criterion]\label{prop:CN-stability}
An extremal domain $\Om$ is stable if and only if
\begin{equation}\label{eq:stability}
 \Qf(v):=\int_\Om\bigl(|\grad v|^2-\lambda v^2\bigr)\,\dd V
 +\int_\Sig Hv^2\,\dd A\ge0
\end{equation}
for every $v\in C^\infty(\overline\Om)$ satisfying
\[
\int_\Sig v\,\dd A=0.
\]
\end{proposition}

This is \cite[Proposition 3.6]{CavalcanteNunes}, written in the present notation.  A bulk test function satisfying the zero-boundary-mean condition above will be called \emph{admissible}.  We write $\Qf(v,w)$ for the associated symmetric bilinear form.

We will also use admissible functions in $H^1(\Om)$.  The stability inequality extends to this space by density and continuity of the trace map.  More precisely, given $v\in H^1(\Om)$ with zero boundary mean, choose smooth functions $v_k\to v$ in $H^1(\Om)$ and replace each $v_k$ by
\[
 v_k-\frac{1}{|\Sig|}\int_\Sig v_k\,\dd A.
\]
The subtracted constants tend to zero, so the resulting admissible sequence still converges to $v$ in $H^1(\Om)$.  Since $H$ is bounded on the smooth compact boundary, $\Qf$ is continuous on $H^1(\Om)$, and \eqref{eq:stability} passes to the limit.

\section{Stability and rotational rigidity}
We choose the axis so that the normalized latitude derivatives have zero boundary mean.  For $e\in\Sn$, define
\[
 \mathcal F(e):=\int_\Om d_{\Sn}(e,x)\,\dd V(x)
              =\int_\Om\arccos(e\cdot x)\,\dd V(x).
\]

\begin{lemma}[Distance centering]\label{lem:distance-centering}
There exists an axis $e\in\Sn$ such that, with
\[
 t:=e\cdot x,\qquad \rho:=\sqrt{1-t^2},\qquad
 \omega:=\frac{x-te}{\rho},
\]
one has
\begin{equation}\label{eq:distance-balance}
 \int_\Om\omega\,\dd V=0\qquad\text{in }e^\perp.
\end{equation}
The values assigned to $\omega$ at $x=\pm e$ do not affect this integral.
\end{lemma}

\begin{proof}
The function $\mathcal F$ is continuous and attains a minimum on $\Sn$.  It is $C^1$, and for $a\perp e$,
\[
 d\mathcal F_e(a)
 =-\int_\Om\frac{a\cdot x}{\sqrt{1-(e\cdot x)^2}}\,\dd V
 =-a\cdot\int_\Om\omega\,\dd V.
\]
Indeed, spherical distance is $1$-Lipschitz in its first argument, its directional derivative exists for $x\ne\pm e$, and $|a\cdot x|\le |a|\rho$.  Dominated convergence justifies differentiation under the integral and continuity of the gradient.  At a minimum the gradient vanishes, proving \eqref{eq:distance-balance}.
\end{proof}

Fix an axis as in Lemma~\ref{lem:distance-centering} and choose an orthonormal basis $e_1,\dots,e_n$ of $e^\perp$.  Write
\[
 \omega_i:=e_i\cdot\omega,
 \qquad X_e:=\grad t,\qquad \phi_e:=X_e\phi,
 \qquad \nu_e:=e\cdot\nu.
\]
On $\Sn\setminus\{e,-e\}$ define the latitude-tangent vector fields
\[
 Z_i:=\rho(e_i-\omega_i\omega),
 \qquad v_i:=Z_i\phi,\qquad i=1,\dots,n.
\]
For the calculations below, it is useful to use polar coordinates about $e$:
\[
 x=\cos r\,e+\sin r\,\omega,
 \qquad g=\dd r^2+\sin^2r\,g_{\mathbb S^{n-1}},
 \qquad \rho=\sin r.
\]
The field $Z_i$ corresponds, at fixed $r$, to the conformal gradient of the coordinate $\omega_i$ on the unit sphere $\mathbb S^{n-1}$.  Hence
\[
 v_i=\ip{\grad_\omega\phi}{e_i},
 \qquad \sum_{i=1}^n\omega_i v_i=0,
 \qquad \sum_{i=1}^n v_i^2=|\grad_\omega\phi|^2,
\]
where $\grad_\omega$ and $\Lap_\omega$ act on the unit angular sphere at fixed $r$.

\begin{lemma}[Admissibility of the normalized derivatives]\label{lem:normalized-admissibility}
The fields $Z_i$, extended by zero at the poles, are Lipschitz.  The functions $v_i$ belong to $H^1(\Om)$ and satisfy
\[
 \int_\Sig v_i\,\dd A=0.
\]
\end{lemma}

\begin{proof}
Using $y:=x-te\in e^\perp$ as a smooth local coordinate near either pole,
\[
 Z_i=|y|e_i-\frac{y_i y}{|y|}.
\]
This expression is $O(|y|)$ and has bounded first derivatives away from the origin; its zero extension is Lipschitz.  Smoothness of $\phi$ up to the boundary then gives
\begin{equation}\label{eq:pole-bounds}
 v_i=O(\rho),\qquad |\grad v_i|=O(1)
\end{equation}
near either pole in $\overline\Om$, including a pole on $\Sig$.

Since $\omega_i$ is independent of $r$, the warped-product metric gives
\[
 Z_i=\rho^2\grad_{\mathbb S^n}\omega_i,
\]
and therefore
\[
 \divg_{\mathbb S^n} Z_i
 =\divg_{\mathbb S^n}\!\left(\rho^2\grad_{\mathbb S^n}\omega_i\right)
 =\Lap_\omega\omega_i
 =-(n-1)\omega_i.
\]
This equality holds weakly across the poles as well.  On $\Sig$, one has $v_i=c\ip{Z_i}{\nu}$, so the divergence theorem and \eqref{eq:distance-balance} give
\[
 \int_\Sig v_i\,\dd A
 =c\int_\Om\divg Z_i\,\dd V
 =-c(n-1)\int_\Om\omega_i\,\dd V=0.
\]
Alternatively, one may apply the divergence theorem after removing small balls of radius $\varepsilon$ about the poles.  The additional fluxes are $O(\varepsilon^n)$ and tend to zero.
\end{proof}

Define the angular defect
\[
 \Edef:=\rho^2|\grad\phi|^2-\phi_e^2\ge0.
\]
At a regular point, the latitude-tangent projection of $\grad\phi$ is
\[
 \grad\phi-\frac{\phi_e}{\rho^2}X_e.
\]
Since $|X_e|^2=\rho^2$, the polar-coordinate identities give
\begin{equation}\label{eq:angular-defect}
 \Edef
 =\rho^2\left|\grad\phi-\frac{\phi_e}{\rho^2}X_e\right|^2
 =|\grad_\omega\phi|^2
 =\sum_{i=1}^n v_i^2.
\end{equation}
Thus $\Edef$ measures precisely the variation of $\phi$ along the latitudes.

\begin{lemma}[Interior and boundary equations]\label{lem:normalized-equations}
\begin{equation}\label{eq:normalized-interior}
 (\Lap+\lambda)v_i
 =\frac{n-3}{\rho^2}v_i
  -\frac{2\omega_i}{\rho^2}\Lap_\omega\phi,
 \qquad i=1,\dots,n,\quad \text{in }\Om\setminus\{e,-e\}.
\end{equation}
Moreover,
\begin{equation}\label{eq:normalized-Robin}
 \partial_\nu v_i+Hv_i
 =-c\omega_i\left(1-\frac{\nu_e^2}{\rho^2}\right)
 \qquad \text{on }\Sig\setminus\{e,-e\}.
\end{equation}
Consequently,
\[
 \sum_i v_i(\Lap+\lambda)v_i
 =\frac{n-3}{\rho^2}\Edef,
 \qquad
 \sum_i v_i(\partial_\nu v_i+Hv_i)=0.
\]
\end{lemma}

\begin{proof}
Since $\grad_\omega\phi$ is tangent to $\mathbb S^{n-1}$,
\[
 v_i=\ip{\grad_\omega\phi}{e_i}
 =\ip{\grad_\omega\phi}{\grad_\omega\omega_i}.
\]
Applying the Bochner product formula on $\mathbb S^{n-1}$ gives
\begin{align*}
 \Lap_\omega v_i
 &={}
 \ip{\grad_\omega\Lap_\omega\phi}{\grad_\omega\omega_i}
 +\ip{\grad_\omega\phi}{\grad_\omega\Lap_\omega\omega_i} \\
 &\quad
 +2\ip{\nabla_\omega^2\phi}{\nabla_\omega^2\omega_i}
 +2\operatorname{Ric}_{\mathbb S^{n-1}}
   (\grad_\omega\phi,\grad_\omega\omega_i).
\end{align*}
Using
\[
 \nabla_\omega^2\omega_i=-\omega_i g_{\mathbb S^{n-1}},
 \qquad
 \Lap_\omega\omega_i=-(n-1)\omega_i,
 \qquad
 \operatorname{Ric}_{\mathbb S^{n-1}}=(n-2)g_{\mathbb S^{n-1}},
\]
we obtain
\begin{equation}\label{eq:angular-bochner}
 \Lap_\omega v_i
 =\ip{\grad_\omega\Lap_\omega\phi}{\grad_\omega\omega_i}
 +(n-3)v_i-2\omega_i\Lap_\omega\phi.
\end{equation}
Since $\omega_i$ is independent of $r$, differentiating the polar-coordinate equation
\[
 \phi_{rr}+(n-1)\cot r\,\phi_r
 +\rho^{-2}\Lap_\omega\phi+\lambda\phi=0
\]
in the $\grad_\omega\omega_i$ direction gives
\[
 (v_i)_{rr}+(n-1)\cot r\,(v_i)_r
 +\rho^{-2}\ip{\grad_\omega\Lap_\omega\phi}{\grad_\omega\omega_i}
 +\lambda v_i=0.
\]
Substituting \eqref{eq:angular-bochner} and using the polar-coordinate formula for $\Lap v_i$ yields \eqref{eq:normalized-interior}.

For the boundary equation, the overdetermined data give
\[
 \grad\phi=c\nu\qquad\text{on }\Sig.
\]
If $T\in T\Sig$, differentiating $\phi_\nu=c$ in the $T$ direction gives
\[
 \nabla^2\phi(\nu,T)=0.
\]
Moreover, if $T_1,\dots,T_{n-1}$ is an orthonormal frame tangent to $\Sig$, then $\phi=0$ on $\Sig$ implies
\[
 \nabla^2\phi(T_\alpha,T_\alpha)
 =c\ip{\nabla_{T_\alpha}\nu}{T_\alpha}.
\]
Since $\Lap\phi=0$ on $\Sig$, tracing yields
\begin{equation}\label{eq:boundary-Hessian}
 \nabla^2\phi(\nu,T)=0\quad(T\in T\Sig),
 \qquad \nabla^2\phi(\nu,\nu)=-cH.
\end{equation}
Hence, for every smooth tangent vector field $Z$ near a regular boundary point,
\begin{align*}
 \partial_\nu(Z\phi)
 &=\nabla^2\phi(\nu,Z)+\ip{\grad\phi}{\nabla_\nu Z}\\
 &=-cH\ip{Z}{\nu}+c\ip{\nabla_\nu Z}{\nu}.
\end{align*}
Since $Z\phi=c\ip{Z}{\nu}$ on $\Sig$, we obtain
\[
 \partial_\nu(Z\phi)+H(Z\phi)
 =c\ip{\nabla_\nu Z}{\nu}.
\]

Write
\[
 \nu^L:=\nu-\frac{\nu_e}{\rho^2}X_e,
 \qquad |\nu^L|^2=1-\frac{\nu_e^2}{\rho^2},
\]
so that $\nu^L$ is the component of $\nu$ tangent to the latitude.  From
\[
 \omega=\frac{x-te}{\rho}
\]
we obtain
\[
 d_\nu\omega
 =\frac{\nu-\nu_e e}{\rho}
  +\frac{t\nu_e}{\rho^2}\omega
 =\frac{\nu^L}{\rho}.
\]
Also
\[
 \partial_\nu\rho=-\frac{t\nu_e}{\rho}
 =\ip{\omega}{\nu}.
\]
Since $Z_i$ is tangent to $\Sn$, its covariant and ambient derivatives have the same contraction with $\nu$:
\[
 \ip{\nabla_\nu Z_i}{\nu}
 =\ip{D_\nu Z_i}{\nu},
\]
where $D$ denotes the Euclidean derivative in $\R^{n+1}$.  Differentiating
\[
 Z_i=\rho(e_i-\omega_i\omega)
\]
gives
\begin{align*}
 \ip{D_\nu Z_i}{\nu}
 &=(\partial_\nu\rho)\ip{e_i-\omega_i\omega}{\nu}
   -\rho(d_\nu\omega_i)\ip{\omega}{\nu}
   -\rho\omega_i\ip{d_\nu\omega}{\nu}.
\end{align*}
Since
\[
 d_\nu\omega_i=\frac1\rho\ip{\nu^L}{e_i},
 \qquad
 \ip{e_i-\omega_i\omega}{\nu}=\ip{\nu^L}{e_i},
\]
the first two terms cancel.  Therefore
\[
 \ip{\nabla_\nu Z_i}{\nu}
 =-\omega_i\ip{\nu^L}{\nu}
 =-\omega_i|\nu^L|^2.
\]
Applying the preceding boundary identity with $Z=Z_i$ proves \eqref{eq:normalized-Robin}.  Both contractions in the statement now follow from $\sum_i\omega_i v_i=0$ and \eqref{eq:angular-defect}.
\end{proof}

\begin{proposition}[Normalized angular trace identity]\label{prop:angular-trace}
The admissible functions $v_i$ satisfy
\begin{equation}\label{eq:normalized-trace}
 \sum_{i=1}^n\Qf(v_i)
 =-(n-3)\int_\Om\frac{\Edef}{\rho^2}\,\dd V.
\end{equation}
The identity itself holds for any axis; the distance-centering condition ensures admissibility.
\end{proposition}

\begin{proof}
Integration by parts and Lemma~\ref{lem:normalized-equations} give
\[
 \begin{aligned}
 \sum_i\Qf(v_i)
 &=-\int_\Om\sum_i v_i(\Lap+\lambda)v_i\,\dd V
   +\int_\Sig\sum_i v_i(\partial_\nu v_i+Hv_i)\,\dd A\\
 &=-(n-3)\int_\Om\frac{\Edef}{\rho^2}\,\dd V.
 \end{aligned}
\]
To justify this calculation when a pole belongs to $\overline\Om$, first remove a geodesic ball of radius $\varepsilon$ about each such pole.  By \eqref{eq:pole-bounds}, the additional integrals of $v_i\partial_\nu v_i$ are $O(\varepsilon^n)$.  Moreover, \eqref{eq:angular-defect} gives $\Edef/\rho^2=O(1)$ near the poles.  Passing to the limit proves \eqref{eq:normalized-trace} without an additional pole contribution.
\end{proof}

\begin{corollary}[Rotational rigidity]\label{thm:rotational-rigidity}
Assume $n\ge3$.  If $\Om$ is stable extremal, then $\Edef\equiv0$ for an axis chosen as in Lemma~\ref{lem:distance-centering}.  In particular, $\phi$ is constant on each connected component of every regular latitude slice of $\Om$.
\end{corollary}

\begin{proof}
Each $v_i$ is admissible by Lemma~\ref{lem:normalized-admissibility}.  If $n\ge4$, stability and \eqref{eq:normalized-trace} immediately give $\Edef=0$ on the regular set.  At the poles $\rho=0$ and $X_e=0$, so $\Edef=0$ there as well.

Suppose now that $n=3$.  The trace in \eqref{eq:normalized-trace} vanishes, so $\Qf(v_i)=0$ for every $i$.  For any $\psi\in C_c^\infty(\Om)$, the function $v_i+s\psi$ is admissible for every real $s$.  Nonnegativity of $\Qf(v_i+s\psi)$ therefore gives $\Qf(v_i,\psi)=0$.  Hence
\[
 (\Lap+\lambda)v_i=0\qquad\text{in }\Om
\]
in the distributional sense.  Comparing this equation with \eqref{eq:normalized-interior} on the regular set gives
\[
 \omega_i\Lap_\omega\phi=0\quad\text{for every }i.
\]
Since $|\omega|=1$, it follows that $\Lap_\omega\phi=0$.

To conclude without imposing regularity on the latitude slices, consider the globally smooth vector field
\[
 \mathcal A:=\rho^2\grad\phi-\phi_eX_e.
\]
On the regular set, the polar-coordinate divergence formula gives
\[
 \divg\mathcal A=\Lap_\omega\phi,
 \qquad \ip{\mathcal A}{\grad\phi}=\Edef.
\]
Thus $\divg\mathcal A=0$ everywhere by continuity.  Since $\phi=0$ on $\Sig$, integration by parts yields
\[
 0=\int_\Om\phi\divg\mathcal A\,\dd V
  =-\int_\Om\Edef\,\dd V.
\]
Consequently $\Edef\equiv0$.  The constancy on latitude components follows from \eqref{eq:angular-defect}.
\end{proof}

By Corollary~\ref{thm:rotational-rigidity}, $\phi$ is constant on each connected component of $\Om\cap L_s$, where $L_s:=\{x\in\Sn:e\cdot x=s\}$ and $s\in(-1,1)$.  Since $\phi>0$ in $\Om$ and $\phi=0$ on $\partial\Om$, every nonempty slice $\Om\cap L_s$ must equal the whole latitude $L_s$.  Connectedness of $\Om$ and smoothness of $\partial\Om$ then imply that $\Om$ is either a geodesic ball or a genuine rotational band.

\section{Rotational domains and completion of the proof}
It remains to exclude the genuine rotational band.  We first establish the nonvanishing of the unweighted barycenter, independently of the distance-centered axis used in Section~3.  For $a\in\R^{n+1}$, set
\[
 x_a(x):=\ip{x}{a},
 \qquad X_a:=\grad x_a=a-x_ax,
 \qquad \phi_a:=\ip{\grad\phi}{X_a},
 \qquad \nu_a:=\ip{a}{\nu}.
\]
Then
\[
 \nabla^2x_a=-x_ag,
 \qquad \Lap x_a=-nx_a,
 \qquad |X_a|^2=|a|^2-x_a^2.
\]

\begin{lemma}\label{lem:conformal-basic}
For every $a\in\R^{n+1}$,
\[
(\Lap+\lambda)\phi_a=(n-2)\phi_a+2\lambda x_a\phi
 \qquad\text{in }\Om,
\]
and on $\Sig$,
\[
\phi_a=c\nu_a,
 \qquad
 \partial_\nu\phi_a+H\phi_a=-cx_a.
\]
\end{lemma}

\begin{proof}
The Bochner product formula, \eqref{eq:eigen}, the coordinate identities above, and $\operatorname{Ric}_{\Sn}=(n-1)g$ give
\[
 \Lap\ip{\grad\phi}{\grad x_a}
 =(-\lambda+n-2)\phi_a+2\lambda x_a\phi,
\]
which proves the asserted interior equation.  On the boundary $\grad\phi=c\nu$, hence $\phi_a=c\nu_a$.

For the second identity, use the boundary Hessian relations \eqref{eq:boundary-Hessian} and $\nabla_\nu X_a=-x_a\nu$.  Therefore
\[
 \partial_\nu\phi_a
 =\nabla^2\phi(\nu,X_a)+\ip{\grad\phi}{\nabla_\nu X_a}
 =-H\phi_a-cx_a.
\]
\end{proof}

Define the unweighted barycenter
\[
B:=\int_\Om x\,\dd V\in\R^{n+1}.
\]

\begin{proposition}[Barycenter obstruction]\label{prop:B-nonzero}
If $n\ge3$ and $\Om$ is stable extremal, then $B\neq0$.
\end{proposition}

\begin{proof}
Suppose, to the contrary, that $B=0$.  For an orthonormal basis $a_1,\dots,a_{n+1}$ of $\R^{n+1}$, the divergence theorem gives
\[
 \int_\Sig\phi_{a_j}\,\dd A
 =c\int_\Sig\nu_{a_j}\,\dd A
 =c\int_\Om\Lap x_{a_j}\,\dd V
 =-cn\int_\Om x_{a_j}\,\dd V=0.
\]
Thus every $\phi_{a_j}$ is admissible.  By integration by parts and Lemma~\ref{lem:conformal-basic},
\[
 \Qf(\phi_{a_j})
 =-\int_\Om\phi_{a_j}(\Lap+\lambda)\phi_{a_j}\,\dd V
 -c^2\int_\Sig x_{a_j}\nu_{a_j}\,\dd A.
\]
Summing in $j$ and using
\[
 \sum_jx_{a_j}\phi_{a_j}=0,
 \qquad
 \sum_j\phi_{a_j}^2=|\grad\phi|^2,
 \qquad
 \sum_jx_{a_j}\nu_{a_j}=x\cdot\nu=0,
\]
we obtain
\[
 \sum_{j=1}^{n+1}\Qf(\phi_{a_j})
 =-(n-2)\int_\Om|\grad\phi|^2\,\dd V
 =-(n-2)\lambda<0,
\]
contradicting stability.
\end{proof}

We now show that extremality alone forces a rotational band to be equator-symmetric.

\begin{lemma}[Extremal rotational bands are equator-symmetric]\label{lem:centered-band}
If $\Om=\{a<t<b\}$ is an extremal rotational band, then $a=-b$.
\end{lemma}

\begin{proof}
By rotational invariance and simplicity of the first eigenvalue, the positive first eigenfunction is radial, say $\phi=f(t)$.  Set
\[
 \xi:=\arcsin t,\qquad L:=-\arcsin a,\qquad R:=\arcsin b,
 \qquad u(\xi):=f(\sin \xi).
\]
Then $-\pi/2<-L<R<\pi/2$, and $u$ solves the following Sturm--Liouville equation:
\[
 u''-(n-1)\tan \xi\,u'+\lambda u=0
 \quad\text{in }(-L,R),
 \qquad
 u(-L)=u(R)=0,
 \qquad u>0.
\]
At the two boundary components the outward unit normals are $-\partial_\xi$ and $\partial_\xi$, respectively.  Since extremality gives $\phi_\nu=c<0$ on all of $\partial\Om$,
\[
 u'(-L)=-c>0,
 \qquad
 u'(R)=c<0.
\]
For
\[
 E(\xi):=\frac12\bigl(u'(\xi)^2+\lambda u(\xi)^2\bigr)
\]
the differential equation gives
\[
 E'(\xi)=(n-1)\tan \xi\,u'(\xi)^2.
\]
The endpoint slopes have equal magnitude, so $E(-L)=E(R)$ and hence
\[
 \int_{-L}^{R} \tan \xi\,u'(\xi)^2\,\dd \xi=0.
\]
Since $u$ is nonconstant, this identity forces $-L<0<R$, and therefore $L,R>0$.

Suppose, to the contrary, that $L>R$.  On $[-R,0]$ define
\[
 h(\xi):=u(\xi)-u(-\xi).
\]
This Sturm--Liouville equation is invariant under $\xi\mapsto-\xi$, so $h$ solves the same equation.  Moreover,
\[
 h(-R)=u(-R)>0,
 \qquad h(0)=0.
\]
We claim that $h>0$ on $[-R,0)$.  Otherwise let $\xi_0<0$ be the largest interior zero of $h$; then $\xi_0$ and $0$ are consecutive zeros.  The solutions $h$ and $u$ are linearly independent, since $h(0)=0<u(0)$ and $h\not\equiv0$.  Sturm separation would therefore force $u$ to vanish in $(\xi_0,0)$, contradicting $u>0$.  Hence
\[
 u(-\xi)>u(\xi),\qquad 0<\xi<R.
\]

Using the equation in the form
\[
 u'^2=(uu')'-(n-1)\tan \xi\,uu'+\lambda u^2
\]
and integrating by parts, with $u=0$ at both endpoints, gives
\[
 \int_{-L}^{R}\tan \xi\,u'^2\,\dd \xi
 =\int_{-L}^{R}\tan \xi\bigl(\lambda+n\sec^2\xi\bigr)u^2\,\dd \xi.
\]
Set
\[
 G(\xi):=\tan \xi\bigl(\lambda+n\sec^2\xi\bigr).
\]
Then $G$ is odd and $G(\xi)>0$ for $\xi>0$.  Therefore
\[
 \begin{aligned}
 \int_{-L}^{R}G(\xi)u(\xi)^2\,\dd \xi
 &=\int_{-L}^{-R}G(\xi)u(\xi)^2\,\dd \xi\\
 &\quad+\int_0^R G(\xi)\bigl(u(\xi)^2-u(-\xi)^2\bigr)\,\dd \xi<0.
 \end{aligned}
\]
This contradicts $\int_{-L}^{R}\tan \xi\,u'^2\,\dd \xi=0$.  Thus $L\le R$.  Applying the same argument after reflection $\xi\mapsto-\xi$ gives $R\le L$.  Hence $L=R$, and therefore $a=-b$.
\end{proof}

We can now conclude the proof of the main theorem.
\begin{proof}[Proof of Theorem~\ref{thm:main}]
Choose an axis $e$ as in Lemma~\ref{lem:distance-centering}.  Corollary~\ref{thm:rotational-rigidity} gives $\Edef\equiv0$, and the reduction at the end of Section~3 shows that $\Om$ is either a geodesic ball or a genuine rotational band.  Proposition~\ref{prop:B-nonzero} gives $B\neq0$.  In the latter case Lemma~\ref{lem:centered-band} gives
\[
 \Om=\{-b<t<b\}
\]
for some $b\in(0,1)$.  Rotational symmetry eliminates the $e^\perp$ component of the barycenter, while
\[
 B\cdot e
 =|\mathbb S^{n-1}|\int_{-b}^{b}
 t(1-t^2)^{\frac{n-2}{2}}\,\dd t=0.
\]
Thus $B=0$, contradicting Proposition~\ref{prop:B-nonzero}.  Hence $\Om$ is a geodesic ball.
\end{proof}

\section*{Statements and Declarations}
\noindent\textbf{Funding.}
This work was supported by Grant-in-Aid for JSPS Fellows (No.~JP25KJ0086) and by JSPS Grants-in-Aid for Early-Career Scientists (No.~JP24K16956).

\medskip
\noindent\textbf{Declaration of AI use.}
During the preparation of this manuscript, the author used ChatGPT (OpenAI) to assist with mathematical discussions and the revision of the manuscript. All mathematical results and proofs were independently verified by the author, who takes full responsibility for the content of the manuscript.

\bigskip
\noindent
\textsc{Research Institute for Science and Engineering, Waseda University}\\
3-4-1 Okubo, Shinjuku-ku, Tokyo 169-8555, Japan\\
\textit{Email address:} \href{mailto:sk.koryo@moegi.waseda.jp}{\texttt{sk.koryo@moegi.waseda.jp}}

\end{document}